\documentclass[10pt,reqno]{amsart}
\usepackage[abbrev]{amsrefs}
\usepackage{mathtools}
\mathtoolsset{showonlyrefs}
 \allowdisplaybreaks 
\usepackage[english]{babel}
\usepackage{ragged2e}
\usepackage[utf8]{inputenc}
\usepackage[T1]{fontenc}
\usepackage{amsmath}
\usepackage{amsfonts}
\usepackage{nccmath}
\usepackage{enumitem}

\usepackage{etoolbox}
\makeatletter
\pretocmd{\tableofcontents}{%
  \begingroup
  \setlength{\parskip}{0pt}%
  \setlength{\baselineskip}{15pt}%
}{}{}

\apptocmd{\tableofcontents}{%
  \endgroup
}{}{}
\makeatother

\makeatletter
\newcommand\@dotsep{4.5}
\def\@tocline#1#2#3#4#5#6#7{\relax
  \ifnum #1>\c@tocdepth 
  \else
    \par \addpenalty\@secpenalty\addvspace{#2}%
    \begingroup \hyphenpenalty\@M
    \@ifempty{#4}{%
      \@tempdima\csname r@tocindent\number#1\endcsname\relax
    }{%
      \@tempdima#4\relax
    }%
    \parindent\z@ \leftskip#3\relax \advance\leftskip\@tempdima\relax
    \rightskip\@pnumwidth plus1em \parfillskip-\@pnumwidth
    #5\leavevmode\hskip-\@tempdima{#6}\nobreak
    \leaders\hbox{$\m@th\mkern \@dotsep mu\hbox{.}\mkern \@dotsep mu$}\hfill
    \nobreak
    \hbox to\@pnumwidth{\@tocpagenum{\ifnum#1=1\bfseries\fi#7}}\par
    \nobreak
    \endgroup
  \fi}
\AtBeginDocument{%
\expandafter\renewcommand\csname r@tocindent0\endcsname{0pt}
}
\def\l@subsection{\@tocline{2}{0pt}{2.5pc}{5pc}{}}
\makeatother

\usepackage{amssymb}
\usepackage{graphicx}
\usepackage{amsmath,amsfonts,amsthm,amssymb,amscd, appendix, verbatim}
\usepackage{xpatch}
\usepackage{parskip}
\usepackage{setspace, color}
\usepackage{array}
\usepackage{cite}
\usepackage{hyperref}
\numberwithin{equation}{section}

\newcommand{\R}{\mathbb{R}}
\newcommand{\N}{\mathbb{N}}
\newcommand{\eps}{\varepsilon}

\usepackage{anysize}
\usepackage{lineno}
\DeclareMathSymbol{\shortminus}{\mathbin}{AMSa}{"39}

\marginsize{2cm}{2cm}{1.5cm}{1.5cm}

\newtheorem{theorem}{Theorem}[section]
\newtheorem{proposition}[theorem]{Proposition}
\newtheorem{lemma}[theorem]{Lemma}
\newtheorem{remark}[theorem]{Remark}
\newtheorem{de}[theorem]{Definition}
\newtheorem{corollary}[theorem]{Corollary}

\numberwithin{equation}{section}
\title[Large data scattering for the focusing gKdV]{Scattering for the focusing generalized Korteweg-de Vries equation}

\date{}

\author{Luccas Campos}
\address{Departamento de Matemática, ICEx, Universidade Federal de Minas Gerais, Av. Antônio Carlos, 6627, 30123-970 Belo Horizonte, MG, Brazil}
\email{luccas@mat.ufmg.br}

\author{ Thyago S. R. Santos}
\address{Instituto de Matemática, Estatística e Computação Científica (IMECC), UNICAMP, Campinas, SP, 13083-859, Brazil.}
\email{thyagosr@unicamp.br}

\begin{document}

\begin{abstract}
\noindent We consider the generalized Korteweg-de Vries equation in the focusing regime. For every even integer $k>4$, we establish scattering in the energy space $H^1(\mathbb R)$ for initial data satisfying suitable mass-energy and mass-kinetic energy conditions below the ground-state threshold. The main ingredient is a quantitative monotonicity formula, extending a result of Tao from the defocusing to the focusing setting under additional restrictions. To the best of our knowledge, this is the first large-data scattering result for the focusing gKdV equation.
\end{abstract}
\maketitle
\section{Introduction}

In this work, we consider the generalized Korteweg-de Vries equation
\begin{equation}\label{eq:gkdv}
\begin{cases}
  u_t+u_{xxx}=\mu\,(u^{k+1})_x,
    \quad (t,x)\in\R\times\R,\\
    u(0,x)=u_0(x),
\end{cases}
    \tag{gKdV}
\end{equation}
where $u=u(t,x)$ is a real-valued function, $k\geq 1$ is an integer,
and $\mu\in\{\pm1\}$. The cases $k=1$ and $k=2$ correspond to the
classical equations of KdV and modified KdV (mKdV), respectively.
For even $k$, the choices $\mu=+1$ and $\mu=-1$ distinguish
the defocusing and focusing regimes, respectively.

The interplay between third-order dispersion and the nonlinear
term gives rise to a rich mathematical structure, making
\eqref{eq:gkdv} a natural setting for the study of both the
well-posedness theory and the qualitative properties of solutions (see \cite{KenigPonceVega1993,FarahLinaresPastor2011}).
The equation is invariant under the scaling
$$
    u_\lambda(t,x):=\lambda^{\frac{2}{k}}
    u(\lambda^3t,\lambda x),\quad \lambda>0.
$$
More precisely, if $u$ is a solution of \eqref{eq:gkdv}, then
so is $u_\lambda$. Since
$$
    \|u_\lambda(t)\|_{\dot H^s}
    =\lambda^{s+\frac{2}{k}-\frac12}
    \|u(\lambda^3t)\|_{\dot H^s},
$$
the homogeneous Sobolev space $\dot H^{s_c}(\R)$,
where
$$
    s_c:=\frac12-\frac2k=\frac{k-4}{2k},
$$
is invariant under this scaling. The index $s_c$ is referred to
as the critical Sobolev exponent. According to its sign, the equation is
classified as mass-subcritical ($k<4$), mass-critical ($k=4$),
or mass-supercritical ($k>4$).

Unlike the classical KdV and mKdV equations, \eqref{eq:gkdv} is not,
in general, a completely integrable system. Nevertheless, it admits two
conserved quantities, namely the mass and the energy, defined
respectively by
\begin{align}
    M(u)&:=\int_{\R}u(t,x)^2\,dx,
    \label{eq:mass}\\
    E(u)&:=\frac12\int_{\R}u_x(t,x)^2\,dx
    +\frac{\mu}{k+2}\int_{\R}u(t,x)^{k+2}\,dx.
    \label{eq:energy}
\end{align}
A characteristic feature of the focusing equation ($\mu=-1$)
is the existence of solitary wave solutions for even $k$. These are traveling
waves of the form
$$
    u(t,x)=Q_c(x-ct-x_0),
$$
where $x_0 \in \R$, $c>0$ and
$$
    Q_c(x)=c^{\frac1k}Q(\sqrt{c}\,x),
$$
where $Q$ is the unique positive, even, decaying solution of the following ODE
$$
    -Q_{xx}+Q-Q^{k+1}=0.
$$
The ground state $Q$ admits the explicit representation
\begin{equation}\label{eq:Q}
    Q(x)=\left(
        \frac{k+2}{2}\operatorname{sech}^2
        \left(\frac{kx}{2}\right)
    \right)^{1/k}.
\end{equation}

Beyond their role as explicit solutions of \eqref{eq:gkdv}, solitary waves play a central role in the qualitative analysis of the focusing equation. The ground state determines the sharp constant in the Gagliardo-Nirenberg inequality and provides a natural threshold for the study of global existence and long-time dynamics. In the present work, it also serves as a reference for identifying regions in the space of conserved quantities where additional monotonicity properties of the solutions can be established.

Our main interest in this paper is the scattering problem for the focusing gKdV equation in the mass-supercritical regime. Recall that a global solution $u\in C(\R:X)$ of \eqref{eq:gkdv} is said to scatter in $X$ if there exist $u_\pm\in X$ such that
\begin{equation}\label{eq:scattering}
    \lim_{t\to\pm\infty}
    \|u(t)-e^{-t\partial_x^3}u_\pm\|_{X}=0.
\end{equation}

The large-data scattering theory for the gKdV equation is well understood only in the defocusing regime. Following the seminal results of Kenig, Ponce, and Vega \cite{KenigPonceVega1993} and the conditional construction of a critical, nonscattering solution by Killip, Kwon, Shao, and Visan \cite{KillipKwonShaoShuanglinVisan2012}, Dodson \cite{Dodson2017} established global well-posedness and scattering for arbitrary initial data in $L^2(\R)$ in the mass-critical case. In the mass-supercritical case, Farah, Linares, Pastor, and Visciglia \cite{FarahLinaresPastorVisciglia2018} proved global well-posedness and scattering for arbitrary initial data in the energy space $H^1(\R)$. These results rely on the concentration-compactness and rigidity method introduced by Kenig and Merle \cite{KenigMerle2006}.

Large-data scattering results for KdV-type equations are still limited. For related dispersive models, Kim and Kwon \cite{KimKwon2019} proved scattering in the energy space $H^{1/2}(\R)$ for the defocusing generalized Benjamin-Ono equation. More recently, Linares, together with the authors \cite{CamposLinaresSantos2026}, proved scattering in the energy space $H^{\alpha/2}(\R)$ for the defocusing $k$-dispersion generalized Benjamin-Ono equation with $\alpha\in(1,2]$ and every even integer $k>4$.

A fundamental ingredient in these developments is the monotonicity formula introduced by Tao \cite{Tao2007}, which asserts that, in the defocusing regime, the center of energy moves to the left strictly faster than the center of mass. When combined with localization arguments, this property provides a mechanism for ruling out solutions whose mass and energy remain spatially concentrated over arbitrarily long time intervals. In particular, it plays a central role in the rigidity arguments underlying the scattering results.

The situation in the focusing regime is substantially different. Although global well-posedness below the ground-state threshold is known, see, for instance, Farah, Linares, and Pastor \cite{FarahLinaresPastor2011}, the corresponding scattering problem remains considerably less understood. For the focusing nonlinear Schrödinger equation between the mass-critical and the energy-critical cases, scattering below the ground state, under mass-energy and mass-kinetic energy conditions of the same type as the ones considered here, was established by Holmer and Roudenko \cite{HolmerRoudenko2008} and Duyckaerts, Holmer, and Roudenko \cite{DuyckaertsHolmerRoudenko2008} (see also Dodson and Murphy \cite{DodsonMurphy2017,DodsonMurphy2018} for a proof based on virial-Morawetz estimates). For \eqref{eq:gkdv}, the dynamics near the ground state and the construction of solutions with prescribed asymptotic behavior have been extensively studied (see, for instance, \cite{MartelMerle2000,MartelMerle2002,Cote2006}), but no large-data scattering result was available in the focusing case. One of the main obstructions is that Tao's monotonicity formula does not extend directly to the focusing equation. Indeed, the change of sign in the nonlinearity produces contributions to the evolution of the relative centers of mass and energy that can no longer be controlled by the algebraic inequalities underlying the defocusing argument.

This is not merely a limitation of the method. The existence of solitary waves, for which the mass and energy densities travel with the same velocity, already precludes an unconditional strict monotonicity result. Furthermore, as we show in Proposition \ref{prop:counterexample-below} below, for $k\in\{6,8,10,12\}$ the monotonicity inequality itself fails, even below the ground-state threshold.

The main contribution of this work is to establish scattering in the energy space for the focusing gKdV equation under suitable scale-invariant mass and energy conditions below the ground-state threshold. 
\begin{theorem}\label{thm:main}
Let $k > 4$ be an even integer, and $\mu=-1$. Then there exists a constant $\nu_*=\nu_*(k)\in(\frac12,1)$ such that, for every $u_0\in H^1(\mathbb R)$ satisfying
$$
 \|u_0\|_{L^2}^{1-s_c}\|\partial_xu_0\|_{L^2}^{s_c}
        <\|Q\|_{L^2}^{1-s_c}\|Q_x\|_{L^2}^{s_c}
    $$
    and
    $$
        M(u_0)^{1-s_c}E(u_0)^{s_c}
        \leq\nu_*\,\, M(Q)^{1-s_c}E(Q)^{s_c},
$$
the corresponding solution $u$ of \eqref{eq:gkdv} with initial data $u(0)=u_0$ is global in time and scatters in $H^1(\mathbb R)$. Moreover, the constant $\nu_*$ can be chosen explicitly and so that
$$
    \lim_{k\to\infty}\nu_*(k)=1.
$$
\end{theorem}

Theorem \ref{thm:main} allows for large data
and requires no symmetry or decay beyond $u_0\in H^1(\R)$. Since $\nu_*(k)\to1$ as
$k\to\infty$, the region covered by the theorem asymptotically fills
the whole region below the ground state.

The key ingredient in our approach is an extension of Tao's
monotonicity formula to the focusing regime. The motivation for
recovering this property below the ground-state threshold comes
from the sharp Gagliardo-Nirenberg inequality. Indeed, below
this threshold, the potential part of the energy can be controlled
by the kinetic part. It is therefore natural to ask whether
a similar control can be obtained for the nonlinear contributions
to the evolution of the centers of mass and energy. Surprisingly,
the answer is negative in general: for $k\in\{6,8,10,12\}$, we construct
in Proposition \ref{prop:counterexample-below} explicit perturbations
of the ground state which lie strictly below the ground-state
threshold, in both the mass-energy and the mass-kinetic energy senses,
and for which the monotonicity formula fails. Thus, below the ground
state, the control of the potential energy by the kinetic energy does
not carry over to the evolution of the centers of mass and energy.

One of the main difficulties arises from the fact that the positive
contribution of the linear part of the equation to the
monotonicity formula involves the quantity
$$
    \Theta(u) = \int_{\R} u^2 \, dx\int_{\R}u_{xx}^2\,dx
    -\left(\int_{\R}u_x^2\,dx\right)^2.
$$
Although this quantity is nonnegative by the Cauchy-Schwarz
inequality, it can be arbitrarily small. In this situation, the usual
interpolation inequalities do not provide sufficient control
of the negative contributions arising from the focusing
nonlinearity. 

Our approach is based on the observation that the difference
between the two sides of the Cauchy-Schwarz inequality
provides additional information about the size of $u$. Note that it only achieves zero in $H^2(\R)$ if $u$ is identically zero. Therefore, smallness of $\Theta$ should imply extra control on $u$.
Indeed, we derive the refined interpolation inequality
$$
    \|u\|_{L^\infty}^4
    \leq\frac{\|u_x\|_{L^2}^2}{\|u_{xx}\|_{L^2}^2}\,\Theta(u),
$$
which controls the $L^\infty$-norm of $u$ in terms of this
difference (see Lemma \ref{lem:linfty}). The idea is that, whenever the positive contribution
of the linear part becomes small, the refined estimate also
provides additional control of the nonlinear terms.
Combining this estimate with the algebraic formulation
introduced by Tao in \cite{Tao2007}, we reduce the monotonicity
problem to a quadratic inequality whose validity can be ensured
by a suitable restriction on the scale-invariant quantity
$
    \|u\|_{L^2}^{1-s_c}\|u_x\|_{L^2}^{s_c}.
$

This allows us to identify a region below the ground state
where a quantitative version of Tao's monotonicity formula
holds. Furthermore, the estimates obtained in the proof
provide an explicit lower bound for the corresponding threshold
and show that it approaches the ground-state threshold as
$k\to\infty$. The restriction $\nu_*<1$ is not an artifact of the
method: since the centers of mass and energy of the solitary
wave $Q(x-t)$ move with the same velocity, such a threshold is
necessarily strictly smaller than $1$. The more striking fact is the
failure of monotonicity strictly below the ground state for
$k\in\{6,8,10,12\}$ mentioned above: for these exponents, explicit data whose center of mass moves faster to the left than the center of energy, at least initially, can be constructed. This behavior is incompatible with scattering if kept for large times, since the monotonicity quantity is asymptotically nonnegative for scattering solutions. 
Therefore, Tao's
monotonicity formula alone cannot yield scattering in the entire region
below the ground state.

Since the kinetic energy is not conserved along the flow of
\eqref{eq:gkdv}, it remains to determine conditions on the
initial data ensuring that the solution stays in this region.
This follows from the energy-trapping given by the sharp Gagliardo-Nirenberg inequality
and the conservation of mass and energy.

Once this is established, we follow the concentration-compactness
and rigidity framework.  The main
point in constructing the critical solution
in the focusing setting is to verify that the restrictions
on the mass and energy of the initial data are inherited by each of the nonlinear profiles in the profile decomposition.
This is achieved by combining the asymptotic decoupling of
the mass and energy with the energy-trapping argument.
As a consequence, the critical solution remains in the region
where our monotonicity formula holds.
Finally, by localizing this formula and using the compactness
properties of the critical solution, we preclude its existence.

\subsection*{Organization of this paper}

In Section \ref{sec:prelim}, we recall the local theory, the
scattering criterion and the energy-trapping argument. Section
\ref{sec:monotonicity} is devoted to the monotonicity formula and to
the counterexamples below the ground-state threshold. In Section
\ref{sec:critical}, we construct the critical solution, and in Section
\ref{sec:rigidity} we rule it out and prove Theorem \ref{thm:main}.

\subsection*{Notations}

We denote by $\mathcal{S}(\R)$ the Schwartz class, $H^s(\R)$, and $\dot H^s(\R)$ the usual inhomogeneous and homogeneous Sobolev spaces, respectively. We use the notation $A\lesssim B$ to mean that $A\leq CB$ for some positive constant $C$, which may depend on the exponent $k$ but is independent of the functions and parameters under consideration. We write $A\approx B$ whenever $A\lesssim B$ and $B\lesssim A$. Any additional dependence of the implicit constants will be indicated explicitly. For the Fourier transform, we adopt the convention $\widehat{f}(\xi)=\int_{\R}e^{-ix\xi}f(x)\,dx$, and $D_x^s$ denotes the Fourier multiplier with symbol $|\xi|^s$. For an interval $I\subset\R$ and $1\leq p,q\leq\infty$, we write $\|u\|_{L^p_xL^q_t(\R\times I)}:=\big\|\|u(\cdot,x)\|_{L^q_t(I)}\big\|_{L^p_x(\R)}$, and $\dot H^{s,p}_xL^q_t(\R\times I)$ denotes the space endowed with the norm $\|D_x^su\|_{L^p_xL^q_t(\R\times I)}$. Finally, we denote by $U(t)=e^{-t\partial_x^3}$ the linear group associated with \eqref{eq:gkdv}.

\subsection*{Acknowledgments}
L. Campos was partially supported by CNPq grants 07733/2023-8 and 404800/2024-6, the CAPES/Cofecub grant 88887.879175/2023-00 and the FAPEMIG grants APQ-03186-24 and APQ-03752-25. T.S.R. Santos was partially supported by the São Paulo Research Foundation (FAPESP)  Grant No.2024/15587-1.

\section{Preliminaries}\label{sec:prelim}

\subsection{Local theory and scattering criterion}

Following the functional framework developed in
\cite{CamposLinaresSantos2024,CamposLinaresSantos2026}
for the $k$-dispersion generalized Benjamin-Ono equation,
with $\alpha=2$, we define, for any time interval
$I\subset\R$, the scattering space
$$
    S(I):=
    L_x^{5k/4}L_t^{5k/2}(\R\times I)
    \cap
    \dot H_x^{s_c+1/2,10}L_t^{10/3}(\R\times I),
$$
endowed with the norm
$$
    \|u\|_{S(I)}
    :=\|u\|_{L_x^{5k/4}L_t^{5k/2}}
    +\|D_x^{s_c+1/2}u\|_{L_x^{10}L_t^{10/3}}.
$$
We also define
$$
S_{loc}(I) = \left\{u:u \in S(J) \text{ for every compact subinterval } J \subset I\right\}.
$$

\begin{de}
\label{def:solution}
Let $I\subset\R$ be an interval containing the origin.
A function $u:I\times\R\to\R$ is said to be a (strong)
solution of \eqref{eq:gkdv} with initial data
$u_0\in H^1(\R)$ if $u\in C(I:H^1)\cap S_{loc}(I)$, 
and satisfies
the Duhamel formula
\begin{equation}\label{eq:duhamel}
    u(t)=U(t)u_0
    +\mu\int_0^t U(t-\tau)
    \partial_x\big(u^{k+1}(\tau)\big)\,d\tau
\end{equation}
for every $t\in I$. We refer to $I$ as the lifespan of $u$. A solution is  called a maximal-lifespan solution if it cannot be extended to any strictly larger interval, and a global solution
if $I=\R$.
\end{de}

The local well-posedness theory developed in
\cite{KenigPonceVega1993,FarahPastor2013}
(see also \cite[Theorem 1.8]{CamposLinaresSantos2024}
with $\alpha=2$) ensures that, for every
$u_0\in H^1(\R)$, there exists a unique maximal solution
$u\in C((-T_-,T_+):H^1)\cap S_{loc}(-T_-,T^+)$ of \eqref{eq:gkdv} conserving
mass and energy, with the local existence time depending only
on $\|u_0\|_{H^1}$. In particular, the solution can be extended
as long as its $H^1$-norm remains bounded. Thus, global
existence follows whenever an a priori uniform bound on the
$H^1$-norm of the solution is available.

As shown in \cite[Proposition 1.5]{CamposLinaresSantos2024},
the control of the $S$-norm plays a fundamental role in
the scattering theory. In particular, the following
criterion reduces the problem of scattering in the energy
space to establishing a global spacetime bound
(see also \cite[Theorem 3.3]{CamposLinaresSantos2026} and \cite[Proposition 3.3]{FarahLinaresPastorVisciglia2018}).

\begin{proposition}
\label{prop:scattering-criterion}
Let $k>4$ and let $u\in C(\R:H^1)\cap S_{loc}(\R)$ be a global solution
of \eqref{eq:gkdv}.

If $\|u\|_{S([0,\infty))}<\infty$, then there exists
$u_+\in H^1(\R)$ such that
$$
    \lim_{t\to+\infty}\|u(t)-U(t)u_+\|_{H^1}=0.
$$
Similarly, if $\|u\|_{S((-\infty,0])}<\infty$, then there
exists $u_-\in H^1(\R)$ such that
$$
    \lim_{t\to-\infty}\|u(t)-U(t)u_-\|_{H^1}=0.
$$
\end{proposition}

Combining Proposition~\ref{prop:scattering-criterion}
with the critical local theory and the persistence
of regularity estimates in
\cite{FarahPastor2013,CamposLinaresSantos2024},
we obtain the following small-data scattering result
(see also \cite[Proposition 3.1]{FarahLinaresPastorVisciglia2018}).

\begin{corollary}
\label{prop:small-data}
Let $k>4$. For every $A>0$, there exists $\delta=\delta(A)>0$
such that if $u_0\in H^1(\R)$ satisfies
$$
    \|u_0\|_{H^1}\leq A,
$$
and
$$
\|U(t)u_0\|_{S(\R)}\leq\delta,
$$
then the corresponding solution of \eqref{eq:gkdv}
is global and scatters in $H^1(\R)$ in both time directions.
\end{corollary}

We emphasize that the preceding results are independent
of the sign of the nonlinearity.

\subsection{Sharp Gagliardo-Nirenberg 
and energy trapping}

We recall the sharp Gagliardo-Nirenberg inequality (see \cite{Nagy1941} or \cite[Theorem 4.1]{FarahLinaresPastor2011})
$$
    \|u\|_{L^{k+2}}^{k+2}
    \leq C_{\mathrm{GN}}
    \|u\|_{L^2}^{\frac{k+4}{2}}
    \|u_x\|_{L^2}^{\frac{k}{2}},
$$
where the optimal constant is given by
$$
    C_{\mathrm{GN}}
    =
    \frac{\|Q\|_{L^{k+2}}^{k+2}}
    {\|Q\|_{L^2}^{\frac{k+4}{2}}
    \|Q_x\|_{L^2}^{\frac{k}{2}}},
$$
and $Q$ is the ground state defined in \eqref{eq:Q}.
Moreover, the Pohozaev identities
(see \cite[Eq. (4.38)]{FarahLinaresPastor2011}) yield
\begin{equation}\label{eq:pohozaevQ}
    \int_{\R}Q_x^2\,dx=\frac{k}{k+4}M(Q).
\end{equation}
In particular, the energy of the ground state is given by
$$
    E(Q)=\frac{k-4}{2(k+4)}M(Q).
$$
We introduce the scale-invariant quantity
$$
    \mathcal{MK}(u):=
    \frac{
        M(u)^{1-s_c}\|u_x\|_{L^2}^{2s_c}
    }{
        M(Q)^{1-s_c}\|Q_x\|_{L^2}^{2s_c}
    }.
$$
Whenever $E(u)\geq0$,
we also define
$$
    \mathcal{ME}(u):=
    \frac{
        M(u)^{1-s_c}E(u)^{s_c}
    }{
        M(Q)^{1-s_c}E(Q)^{s_c}
    }.
$$

In particular, $\mathcal{MK}(Q)=\mathcal{ME}(Q)=1$.

In the focusing case, the sharp Gagliardo-Nirenberg
inequality and the Pohozaev identities yield
\begin{equation}\label{eq:energy-coercivity}
    E(u)\geq
    \frac12\left(
        1-\frac4k\mathcal{MK}(u)^{k/2}
    \right)\|u_x\|_{L^2}^2.
\end{equation}
In particular, for $\mathcal{MK}(u)<1$,
the energy is coercive. It follows from
\eqref{eq:energy-coercivity} that
\begin{equation}\label{eq:ME-MK-relation}
    \mathcal{ME}(u)\geq
    \mathcal{MK}(u)
    \left(
        \frac{k-4\mathcal{MK}(u)^{k/2}}{k-4}
    \right)^{s_c},
\end{equation}
whenever $\mathcal{MK}(u)\leq1$.

We shall use the following quantitative version of the
energy-trapping argument of Farah, Linares, and Pastor
\cite[Theorem 1.4]{FarahLinaresPastor2011}.

\begin{lemma}
\label{lem:energy-trapping}
Let $k>4$ be even, $\mu=-1$, and $\nu\in(0,1)$.
Suppose that $u_0\in H^1(\R)$ satisfies
$$
    \mathcal{MK}(u_0)<1
$$
and
$$
    \mathcal{ME}(u_0)\leq
    \nu\left(
        \frac{k-4\nu^{k/2}}{k-4}
    \right)^{s_c}.
$$
Then the corresponding solution of \eqref{eq:gkdv}
is global and satisfies
$$
    \sup_{t\in\R}\mathcal{MK}(u(t))\leq\nu.
$$
Moreover, for every $t\in\R$,
$$
    E(u(t))\geq
    \frac12\left(
        1-\frac4k\nu^{k/2}
    \right)\|u_x(t)\|_{L^2}^2>0.
$$
\end{lemma}

The result follows from the conservation of mass and energy,
\eqref{eq:ME-MK-relation}, a continuity argument, and the monotonicity on
$[0,1]$ of the function
$$
    z\mapsto z
    \left(\frac{k-4z^{k/2}}{k-4}\right)^{s_c}.
$$
Indeed, this function is strictly increasing and equals $1$ at $z=1$,
so that $\mathcal{ME}(u_0)<1$. If $\mathcal{MK}(u(t))=1$ for some $t$,
then \eqref{eq:ME-MK-relation} would give
$\mathcal{ME}(u_0)=\mathcal{ME}(u(t))\geq1$, a contradiction. By
continuity, $\mathcal{MK}(u(t))<1$ throughout the lifespan, and the
bound $\mathcal{MK}(u(t))\leq\nu$ follows. Global existence then follows from
\eqref{eq:energy-coercivity} and the local theory.

\section{Monotonicity formula}\label{sec:monotonicity}

Throughout the remainder of this paper, we assume that $k>4$
is an even integer. Following the notation introduced by Tao
in \cite{Tao2007}, we define the mass and energy densities,
respectively, by
\begin{align*}
    \rho[u] &:= u^2, \\
     e[u]&:=\frac12u_x^2+\frac{\mu}{k+2}u^{k+2},
\end{align*}
and the corresponding mass and energy currents by
\begin{align}
    j[u]&:=3u_x^2+\frac{2\mu(k+1)}{k+2}u^{k+2},\label{eq:mass-current}\\
   \kappa[u]&:=\frac32u_{xx}^2
       +2\mu(k+1)u^k u_x^2
       +\frac12u^{2k+2}.\label{eq:energy-current}
\end{align}
A direct computation shows that, for Schwartz solutions of
\eqref{eq:gkdv}, these quantities satisfy the following equations
\begin{align}
    \partial_t \rho + \partial_x^3 \rho
    &= \partial_x j, \label{eq:mass-local}\\
    \partial_t e + \partial_x^3 e
    &= \partial_x \kappa. \label{eq:energy-local}
\end{align}
In particular, integrating these identities over $\mathbb{R}$
yields the conservation of mass and energy, respectively.

Now, assuming that $M(u)>0$ and $E(u)>0$, we define the centers of mass
and energy, respectively, by
\begin{align}\label{eq:centers}
    \langle x \rangle_M(t)
    &:=\frac{1}{M(u)}\int_{\R}x\rho[u(t,x)]\,dx,\\    
    \langle x \rangle_E(t)
    &:=\frac{1}{E(u)}\int_{\R}xe[u(t,x)]\,dx.
\end{align}
The evolution of these quantities is governed by the corresponding
local conservation laws. Indeed, multiplying
\eqref{eq:mass-local} and \eqref{eq:energy-local} by $x$ and integrating by parts,
we obtain
\begin{align}
    M(u)\frac{d}{dt}\langle x \rangle_M(t)
    =-\int_{\R}j[u]\,dx=-3\int_{\R}u_x^2\,dx
    -\frac{2\mu(k+1)}{k+2}\int_{\R}u^{k+2}\,dx,
    \label{eq:mass-center}
\end{align}
\begin{align}
    E(u)\frac{d}{dt}\langle x \rangle_E(t)=-\int_{\R}\kappa[u]\,dx=-\frac{3}{2}\int_{\R}u_{xx}^2\,dx
    -2\mu(k+1)\int_{\R}u^ku_x^2\,dx
    -\frac{1}{2}\int_{\R}u^{2k+2}\,dx.
    \label{eq:energy-center}
\end{align}
Combining \eqref{eq:mass-center} and \eqref{eq:energy-center}, we find that the
relative motion of the centers of mass and energy satisfies
\begin{equation}\label{eq:center-difference}
    \frac{d}{dt}\big(
    \langle x \rangle_M(t)-\langle x \rangle_E(t)
    \big)
    =\frac{N[u(t)]}{M(u)E(u)},
\end{equation}
where the functional $N$ is given by
\begin{align}
    N[u]
    :=&\frac{3}{2}\left[
        M(u)\int_{\R}u_{xx}^2\,dx
        -\left(\int_{\R}u_x^2\,dx\right)^2
    \right]+2\mu(k+1)M(u)\int_{\R}u^ku_x^2\,dx
    +\frac{1}{2}M(u)\int_{\R}u^{2k+2}\,dx
    \notag\\
    &-\frac{\mu(k+4)}{k+2}
    \left(\int_{\R}u_x^2\,dx\right)
    \left(\int_{\R}u^{k+2}\,dx\right)-\frac{2(k+1)}{(k+2)^2}
    \left(\int_{\R}u^{k+2}\,dx\right)^2.
    \label{eq:virial-N}
\end{align}
Since both the mass and the energy are conserved and strictly positive,
the monotonicity of the difference
$\langle x \rangle_M-\langle x \rangle_E$
is entirely determined by the sign of $N[u(t)]$.

For this analysis, it is convenient to introduce
a normalized formulation of \eqref{eq:virial-N}. For a nonzero
real-valued function $u\in H^2(\R)$, we define the parameters
$a,b,q,r,s$ through the relations
\begin{align}
    a^2M(u)&=\int_{\R}u_{xx}^2\,dx,
    & b^2M(u)&=\int_{\R}u^{2k+2}\,dx,
    \label{eq:ab-def}\\
    aqM(u)&=\int_{\R}u_x^2\,dx,
    & brM(u)&=\int_{\R}u^{k+2}\,dx,
    \label{eq:qr-def}\\
    absM(u)&=(k+1)\int_{\R}u^ku_x^2\,dx.
    \label{eq:s-def}
\end{align}
In terms of the $L^2$-norm, these parameters can be written as
\begin{align*}
    a:=\frac{\|u_{xx}\|_{L^2}}{\|u\|_{L^2}},
   \quad b:=\frac{\|u^{k+1}\|_{L^2}}{\|u\|_{L^2}}, \quad q:=\frac{\|u_x\|_{L^2}^2}{\|u\|_{L^2}\|u_{xx}\|_{L^2}},
 \quad r:=\frac{\langle u,u^{k+1}\rangle_{L^2}}
    {\|u\|_{L^2}\|u^{k+1}\|_{L^2}},\quad s:=\frac{\langle -u_{xx},u^{k+1}\rangle_{L^2}}
    {\|u_{xx}\|_{L^2}\|u^{k+1}\|_{L^2}},
\end{align*}
where the last identity follows from integration by parts:
\begin{equation}\label{eq:factor-kplus1}
    (k+1)\int_{\R}u^ku_x^2\,dx
    =-\int_{\R}u^{k+1}u_{xx}\,dx
    =\langle -u_{xx},u^{k+1}\rangle_{L^2}.
\end{equation}
Substituting \eqref{eq:ab-def}-\eqref{eq:s-def} into
\eqref{eq:virial-N}, we obtain
\begin{align}
    \frac{N[u]}{M(u)^2a^2}
    &=\frac32(1-q^2)
    +\mu\left(2s-\frac{k+4}{k+2}qr\right)\frac{b}{a} +\frac12\left(1-\frac{4(k+1)}{(k+2)^2}r^2\right)
    \left(\frac{b}{a}\right)^2.
    \label{eq:virial-ars}
\end{align}
Thus, the sign of $N[u]$ is determined by a quadratic polynomial
in the ratio $b/a$, whose coefficients depend only on the normalized
parameters $q,r,s$. The advantage of this formulation is that
these parameters are subject to geometric constraints arising
from their interpretation as inner products of unit vectors
in $L^2(\R)$. More precisely, consider the normalized functions
$$
    f_1=\frac{u}{\|u\|_{L^2}},\quad
    f_2=\frac{-u_{xx}}{\|u_{xx}\|_{L^2}},\quad
    f_3=\frac{u^{k+1}}{\|u^{k+1}\|_{L^2}}.
$$
By construction,
$$
    \langle f_1,f_2\rangle_{L^2}=q,\quad
    \langle f_1,f_3\rangle_{L^2}=r,\quad
    \langle f_2,f_3\rangle_{L^2}=s.
$$
Consequently, the associated Gram matrix
\begin{equation}\label{eq:gram}
   G := \begin{pmatrix}
        1 & q & r\\
        q & 1 & s\\
        r & s & 1
    \end{pmatrix}
\end{equation}
is positive semidefinite. For even $k$, the nontriviality of $u$ gives $q,r,s>0$ and the semidefiniteness of $G$ gives
$q,r,s\leq 1$ and
\begin{equation}\label{eq:gram-consequences}
    1+2qrs-q^2-r^2-s^2\geq 0.
\end{equation}
The last condition can be equivalently written as
\begin{equation}\label{eq:gram-minor}
    (s-qr)^2\leq(1-q^2)(1-r^2).
\end{equation}
In particular, the parameters $q,r,s$ cannot vary independently.
The constraint \eqref{eq:gram-minor}, together with the quadratic
representation \eqref{eq:virial-ars}, provides the starting point
for the analysis of the sign of $N[u]$.

\subsection{Overview of the defocusing case}

In the defocusing case ($\mu=+1$), the monotonicity properties of the
centers of mass and energy are well understood. In \cite{Tao2007}, Tao established that the center of energy moves to the
left strictly faster than the center of mass. In the notation introduced
above, this amounts to proving that $N[u]>0$ for every nontrivial
Schwartz solution. This monotonicity formula is the key tool to preclude soliton-like solutions in the concentration-compactness-rigidity approach.

For completeness, we briefly revisit and adapt Tao's monotonicity argument
within the algebraic framework developed above. This also serves
as a starting point for our subsequent analysis of the focusing case.

\begin{proposition}\label{thm:defocus}
Let $k>4$ be even and let $u$ be a nonzero sufficiently regular solution of \eqref{eq:gkdv} with $\mu=+1$. Then
$$
 M(u)E(u)\frac{d}{dt}(\langle x \rangle_M-\langle x \rangle_E)(t) \geq \frac{k^2}{2(k+2)^2} \left(\int u^{k+2}\, dx \right)^2.
$$

\end{proposition}

\begin{proof}
Since $\mu=+1$, the normalized virial identity is
\begin{align*}
 \frac{N[u]}{M(u)^2a^2}-\frac{k^2}{2(k+2)^2}\frac{r^2 b^2}{a^2}
 ={}&\frac32(1-q^2)
 +\left(2s-\frac{k+4}{k+2}qr\right)\frac ba
 +\frac12\left(1-r^2\right)
       \left(\frac ba\right)^2.
\end{align*}
Since $k>4$,
$$
 \frac{k+4}{k+2}<\sqrt3.
$$
Equation \eqref{eq:gram-minor} gives
$$
 s\geq qr-\sqrt{(1-q^2)(1-r^2)}.
$$
Together with $s\geq0$, this implies
$$
 2s\geq\sqrt3\left(qr-\sqrt{(1-q^2)(1-r^2)}\right).
$$
Indeed, if the expression in parentheses is nonpositive, the claim follows
from $s\geq0$. If it is positive, employ \eqref{eq:gram-minor}. Consequently,
$$
 2s-\frac{k+4}{k+2}qr
 \geq-\sqrt3\sqrt{(1-q^2)(1-r^2)}.
$$
Substituting these inequalities into the virial identity yields
\begin{align*}
 \frac{N[u]}{M(u)^2a^2}-\frac{k^2}{2(k+2)^2} \frac{r^2b^2}{a^2}
 &\geq\frac32(1-q^2)
 -\sqrt3\sqrt{(1-q^2)(1-r^2)}\frac ba
 +\frac12(1-r^2)\left(\frac ba\right)^2\\
 &=\frac12\left(
 \sqrt3\sqrt{1-q^2}-\frac ba\sqrt{1-r^2}
 \right)^2\geq0.
\end{align*}
Thus 
$$
M(u)E(u) \frac{d}{dt}(\langle x \rangle_M-\langle x \rangle_E) =  N[u]\geq \frac{k^2}{2(k+2)^2} \left(\int u^{k+2}\, dx \right)^2.
$$
for every nonzero solution. 
\end{proof}

\subsection{The focusing case}

In the focusing case ($\mu=-1$), the argument developed in the
preceding subsection cannot be directly extended. Indeed, although
the constant and quadratic terms in \eqref{eq:virial-ars} remain
unchanged, the mixed term now takes the form
$$
    \left(\frac{k+4}{k+2}qr-2s\right)\frac{b}{a}.
$$
In the defocusing case, the positivity of $s$, together with the
lower bound provided by \eqref{eq:gram-minor}, allows us to control
the negative contribution of the mixed term by the constant and
quadratic terms. More precisely, the resulting coefficient is
bounded from below by
$-\sqrt{3}\sqrt{(1-q^2)(1-r^2)}$, which is precisely the bound
needed to complete the square.

In the focusing case, however, the contribution involving $s$
has the opposite sign, and a lower bound for the mixed term
requires an upper bound for $s$. From \eqref{eq:gram-minor}, we have
$$
    s\leq qr+\sqrt{(1-q^2)(1-r^2)},
$$
which yields
$$
    \frac{k+4}{k+2}qr-2s
    \geq -\frac{k}{k+2}qr
    -2\sqrt{(1-q^2)(1-r^2)}.
$$
There are two obstructions to applying the preceding argument:
the presence of the additional negative term
$-\frac{k}{k+2}qr$ and the larger coefficient in front of
$\sqrt{(1-q^2)(1-r^2)}$. As a result, the Gram matrix constraints
alone do not provide sufficient control of the mixed term to
establish the positivity of $N[u]$.

This is not merely a limitation of the argument. In fact, the
monotonicity property established in the defocusing case fails
in the focusing regime for $k\in\{6,8,10,12\}$ (see
Proposition \ref{prop:counterexample-below}).
It is therefore natural to seek additional conditions under
which monotonicity can be recovered. In what follows, we address
this question by restricting the mass and energy of the solution
to a suitable scale-invariant region below the threshold determined
by the ground state. 

\subsubsection{Uncertainty principle}

In view of \eqref{eq:virial-N}, the main difficulty in the focusing case is to control the potentially negative contributions to $N[u]$ by its positive terms. To this end, rather than relying merely on the Cauchy-Schwarz inequality, we exploit the additional information contained in its slack. As stated in the introduction, this motivates the introduction of the functional
\begin{equation}\label{eq:delta}
    \Theta(u):=\int u^2\,dx\int u_{xx}^2\,dx
    -\left(\int u_x^2\,dx\right)^2.
\end{equation}
By integration by parts and the Cauchy-Schwarz inequality, we have $\Theta(u)\geq0$. Moreover, in terms of the normalized variables introduced above, we can write
\begin{equation}\label{eq:delta-ars}
    \Theta(u)=M(u)^2a^2(1-q^2).
    %
\end{equation}
The latter representation provides a way to quantify the degeneracy of the positive contribution in \eqref{eq:virial-ars} as $q$ approaches $1$. The key observation is that this degeneracy is accompanied by an additional control on the size of $u$ in $L^\infty$. As we shall see below, this observation leads to refined interpolation inequalities that compensate for the loss of positivity in the focusing case.

\begin{lemma}\label{lem:linfty}
Let $u\in\mathcal{S}(\R)$ be a nonzero real-valued function. Then
\begin{equation}\label{eq:linfty-abq}
    \|u\|_{L^\infty}^4\leq \frac{q}{a}\Theta(u) =  aq(1-q^2)M(u)^2.
\end{equation}
\end{lemma}

\begin{proof}
We first observe that any real-valued function
$f\in \mathcal S(\R)$ satisfies
\begin{equation*}
    f(x)= \frac{1}{2}\left(\int_{-\infty}^x f'(y)\,dy
    -\int_x^\infty f'(y)\,dy\right).
\end{equation*}
Consequently,
\begin{equation*}
    \|f\|_{L^\infty}
    \leq\frac12\|f'\|_{L^1}.
\end{equation*}
We then recall from \eqref{eq:qr-def} that $\|u_x\|_{L^2}^2=aqM(u)$, and compute
$$
    \int\left(u_{xx}+\frac{a}{q}\,u\right)^2\,dx
    =a^2M(u)-2\frac{a}{q}\,aqM(u)+\frac{a^2}{q^2}M(u)
    =\frac{a^2(1-q^2)}{q^2}M(u).
$$
In view of this identity, we consider the auxiliary function
$$
    f=u_x^2+\frac{a}{q}\, u^2.
$$
Observing that
$$
    f'=2u_x\left(u_{xx}+\frac{a}{q}\, u\right),
$$
we apply the inequality above and the Cauchy-Schwarz inequality to obtain
\begin{align*}
    \left\|u_x^2+\frac{a}{q}\, u^2\right\|_{L^\infty}
    &\leq\int\Big|u_x\Big(u_{xx}+\frac{a}{q}\, u\Big)\Big|\,dx\leq\|u_x\|_{L^2}\Big\|u_{xx}+\frac{a}{q}\, u\Big\|_{L^2}=aM(u)\left(\frac{a(1-q^2)}{q}\right)^{1/2}.
\end{align*}
By dropping the $u_x^2$ term, it follows that
$$
    \frac{a}{q}\,\|u\|_{L^\infty}^2
    \leq aM(u)\left(\frac{a(1-q^2)}{q}\right)^{1/2},
$$
and hence
$$
    \|u\|_{L^\infty}^4
    \leq aq(1-q^2)M(u)^2.
$$
This finishes the proof.
\end{proof}

\begin{remark}
    Inequality \eqref{eq:linfty-abq} can be thought as a form of \textit{uncertainty principle}: the degenerate cases are $q=0$ and $q=1$. The former is attained only at $u\equiv 0$ and the latter is not attained in $H^2$, but any sequence of bounded functions in $L^2$ that has the corresponding $q$ converging to $1$ must necessarily converge to $0$ as a tempered distribution.
\end{remark}

Combining the interpolation estimates established in
Lemma~\ref{lem:linfty} with the defining relations for $a$, $b$,
$q$, and $r$, we obtain the following upper bound for the ratio $b/a$.

\begin{lemma}\label{lem:interp}
Let $k>4$ be even and let $u\in\mathcal{S}(\R)$ be a
nonzero real-valued function. Then
\begin{equation}\label{eq:bovera}
    \frac{b}{a}
    \leq
    \mathcal{MK}(u)^{\frac{k}{2}}M(Q)^{\frac{k}{2}}
    \left(\frac{k}{k+4}\right)^{\frac{k-4}{4}}
    rq(1-q^2)^{\frac{k}{4}}.
\end{equation}
\end{lemma}

\begin{proof}
Since $k$ is even, we have
$$
    \int u^{2k+2}\,dx
    \leq \|u\|_{L^\infty}^k\int u^{k+2}\,dx.
$$
In view of \eqref{eq:ab-def} and \eqref{eq:qr-def}, this inequality
can be written as
$$
    b^2M(u)\leq \|u\|_{L^\infty}^k\,brM(u),
$$
and hence
$$
    \frac{b}{a}\leq\frac{r}{a}\|u\|_{L^\infty}^k.
$$
On the other hand, by \eqref{eq:linfty-abq}, we obtain
$$
    \|u\|_{L^\infty}^k
    \leq a^{\frac{k}{4}}M(u)^{\frac{k}{2}}
    q^{\frac{k}{4}}(1-q^2)^{\frac{k}{4}}.
$$
Consequently,
$$
    \frac{b}{a}
    \leq r\,a^{\frac{k-4}{4}}M(u)^{\frac{k}{2}}
    q^{\frac{k}{4}}(1-q^2)^{\frac{k}{4}}.
$$
Finally, using the relation $\|u_x\|_{L^2}^2=aqM(u)$, we write
$$
    a^{\frac{k-4}{4}}M(u)^{\frac{k}{2}}
    =M(u)^{\frac{k+4}{4}}\|u_x\|_{L^2}^{\frac{k-4}{2}}
    q^{-\frac{k-4}{4}}.
$$
Using the Pohozaev identity \eqref{eq:pohozaevQ}, together with
the definition of $s_c$, we obtain
$$
    M(u)^{\frac{k+4}{4}}\|u_x\|_{L^2}^{\frac{k-4}{2}}
    =
    \mathcal{MK}(u)^{\frac{k}{2}}M(Q)^{\frac{k}{2}}
    \left(\frac{k}{k+4}\right)^{\frac{k-4}{4}}.
$$
Substituting these identities into the preceding estimate yields
\eqref{eq:bovera}, completing the proof.
\end{proof}

The relevance of \eqref{eq:bovera} is that the dependence on the
mass and kinetic energy is entirely contained in $\mathcal{MK}(u)$,
while the remaining factors depend only on the normalized
parameters $q$ and $r$. In particular, the factor $(1-q^2)^{k/4}$
provides additional decay as $q$ approaches $1$,
precisely when the positive contribution of $1-q^2$ in
\eqref{eq:virial-ars} degenerates.

\subsection{Monotonicity below the ground state}

The interpolation estimate \eqref{eq:bovera} provides a way to
control the negative contributions to $N[u]$ in terms of the
scale-invariant quantity $\mathcal{MK}(u)$, which normalizes the
mass and the kinetic energy with respect to the ground state.
By construction, $\mathcal{MK}$ is invariant under the scaling
of \eqref{eq:gkdv} and satisfies $\mathcal{MK}(Q)=1$.
We shall work in the region $0<\mathcal{MK}(u)<1$ and show that,
upon imposing a suitable quantitative restriction within this
region, the monotonicity property established in the defocusing
case can be recovered.

\begin{theorem} \label{thm:focus}
Let $k>4$ be even. There exists a constant $\nu_*=\nu_*(k)\in(\frac12,1)$ satisfying
such that every nonzero real-valued Schwartz function $u$ satisfying
$0<\mathcal{MK}(u)\leq\nu_*$ satisfies
$$
    N[u]\geq\frac{3k^2}{8(k+2)^2}\left(\int u^{k+2}\,dx\right)^2.
$$
In particular, if $u$ is a Schwartz solution of \eqref{eq:gkdv}
with $\mu=-1$ satisfying $0<\mathcal{MK}(u(t))\leq\nu_*$, then
$$
    M(u)E(u)\frac{d}{dt}
    \bigl(\langle x\rangle_M-\langle x\rangle_E\bigr)(t)
    \geq\frac{3k^2}{8(k+2)^2}
    \left(\int u(t,x)^{k+2}\,dx\right)^2.
$$
Moreover,
$$
    \lim_{k\to\infty}\nu_*(k)=1.
$$
\end{theorem}

\begin{proof}
\textit{Step 1. Reduction to a quadratic inequality.}
In the focusing case, the identity \eqref{eq:virial-ars} gives
\begin{align}
    \frac{N[u]}{M(u)^2a^2}-\frac{3k^2}{8(k+2)^2}\frac{b^2r^2}{a^2}
    &=\frac32(1-q^2)-\left(2s-\frac{k+4}{k+2}qr\right)\frac{b}{a}
      +\frac18\left(\frac{k^2}{(k+2)^2}r^2+4(1-r^2)\right)\left(\frac{b}{a}\right)^2.
    \label{eq:focus-exact}
\end{align}
Since $b/a>0$, the right-hand side is decreasing in $s$. By
\eqref{eq:gram-minor},
$$
    s\leq qr+\sqrt{(1-q^2)(1-r^2)},
$$
and therefore, by the Cauchy--Schwarz inequality,
$$
    2s-\frac{k+4}{k+2}qr
    \leq\frac{k}{k+2}qr+2\sqrt{(1-q^2)(1-r^2)}
    \leq \left(\frac{k^2}{(k+2)^2}r^2+4(1-r^2)\right)^{\frac12}.
$$
Hence, it suffices to prove
\begin{equation}\label{eq:quad}
    \frac32(1-q^2)-\left(\frac{k^2}{(k+2)^2}r^2+4(1-r^2)\right)^{\frac12}\frac{b}{a}
    +\frac18\left(\frac{k^2}{(k+2)^2}r^2+4(1-r^2)\right)\left(\frac{b}{a}\right)^2\geq0.
\end{equation}
Solving this quadratic inequality in $b/a$, we see that
\eqref{eq:quad} holds whenever
\begin{equation}\label{eq:root}
    \left(\frac{k^2}{(k+2)^2}r^2+4(1-r^2)\right)^{\frac12}\frac{b}{a}\leq 4-2\sqrt{1+3q^2}
    =\frac{6(1-q^2)}{2+\sqrt{1+3q^2}}.
\end{equation}

\medskip
\noindent
\textit{Step 2. Definition of the threshold.}
By \eqref{eq:bovera}, condition \eqref{eq:root} is satisfied provided that
$$
    \mathcal{MK}(u)^{\frac k2}M(Q)^{\frac k2}
    \left(\frac{k}{k+4}\right)^{\frac{k-4}{4}}
    r\left(\frac{k^2}{(k+2)^2}r^2+4(1-r^2)\right)^{\frac12}
    q(1-q^2)^{\frac{k-4}{4}}\bigl(2+\sqrt{1+3q^2}\bigr)\leq 6.
$$
The two variables can be maximized separately. First,
$$
    \sup_{0\leq r\leq1}r\left(\frac{k^2}{(k+2)^2}r^2+4(1-r^2)\right)^{\frac12}
    =\frac{2(k+2)}{\sqrt{(k+4)(3k+4)}},
$$
attained at $r^2=\frac{2(k+2)^2}{(k+4)(3k+4)}$. For the maximization in $q$,
using $\sqrt{1+3q^2}\leq2$ and the fact that $q(1-q^2)^{\frac{k-4}{4}}$
attains its maximum at $q^2=\frac{2}{k-2}$,
$$
    \max_{0\leq q\leq1}q(1-q^2)^{\frac{k-4}{4}}\bigl(2+\sqrt{1+3q^2}\bigr)
    \leq4\left(\frac{2}{k-2}\right)^{\frac12}
    \left(\frac{k-4}{k-2}\right)^{\frac{k-4}{4}}
    \leq\frac{4}{\sqrt{k-2}},
$$
where in the last step we used that
$\left(1+\frac{2}{k-4}\right)^{\frac{k-4}{4}}\geq\sqrt2$ for $k\geq6$.
We are then led to define
\begin{equation}\label{eq:nu-star}
    \nu_*(k):=M(Q)^{-1}\left(\frac{k+4}{k}\right)^{\frac{k-4}{2k}}
    \left[\frac{3\sqrt{(k-2)(k+4)(3k+4)}}{4(k+2)}\right]^{\frac2k}.
\end{equation}
By construction, if $\mathcal{MK}(u)\leq\nu_*$, then \eqref{eq:quad} holds.
In view of \eqref{eq:focus-exact},
$$
    \frac{N[u]}{M(u)^2a^2}\geq\frac{3k^2}{8(k+2)^2}\frac{b^2r^2}{a^2}.
$$
Recalling from \eqref{eq:qr-def} that $brM(u)=\int u^{k+2}\,dx$, we conclude
that
$$
    N[u]\geq\frac{3k^2}{8(k+2)^2}\left(\int u^{k+2}\,dx\right)^2.
$$

\medskip
\noindent
\textit{Step 3. Bounds for the threshold.}
Since $\operatorname{sech}^2(kx/2)\leq4e^{-k|x|}$, we have
$$
    Q^2(x)\leq\big(2(k+2)\big)^{\frac2k}e^{-2|x|},
$$
and hence
$$
M(Q)\leq\big(2(k+2)\big)^{\frac2k}.
$$
Since $(k+4)(3k+4)>3(k+2)^2$ and $\frac{k+4}{k}>1$, it follows from
\eqref{eq:nu-star} that
$$
    \nu_*(k)\geq\left(\frac{3\sqrt{3(k-2)}}{8(k+2)}\right)^{\frac2k}.
$$

One can check that the right-hand side of the last inequality is
nondecreasing for $k\geq6$. Therefore,
$$
    \nu_*(k)\geq\left(\frac{3\sqrt3}{32}\right)^{\frac13}>\frac12
$$
for all $k\geq6$.

To obtain the upper bound for $\nu_*$, we use the ground state itself. Since
$Q(x-t)$ is a solution of \eqref{eq:gkdv}, its mass and energy densities
translate with the same speed, so that $\langle x\rangle_M-\langle x\rangle_E$
is constant and $N[Q]=0$. Since $\mathcal{MK}(Q)=1$, the inequality obtained in
Step~2 cannot hold at $u=Q$. Hence, $\nu_*<1$.

Finally, since $\left(\frac{3\sqrt{3(k-2)}}{8(k+2)}\right)^{\frac2k}\leq\nu_*(k)<1$ and the lower bound
converges to $1$ as $k\to\infty$, we obtain $\nu_*(k)\to1$.

The monotonicity statement for solutions of \eqref{eq:gkdv} now follows from
\eqref{eq:center-difference}, together with the positivity of the energy in
the region $0<\mathcal{MK}(u)\leq\nu_*<1$, which is a consequence of the sharp
Gagliardo--Nirenberg inequality.
\end{proof}

\begin{remark}
The condition $\mathcal{MK}(u)\leq\nu_*$ in
Theorem~\ref{thm:focus} involves the kinetic energy, which
is not conserved along the flow of \eqref{eq:gkdv}. We can,
however, use the energy-trapping argument established in
Lemma~\ref{lem:energy-trapping} to identify conditions on the
initial data that ensure the persistence of monotonicity
throughout the evolution. Assume that
$$
    0<\mathcal{MK}(u_0)<1
$$
and
$$
    \mathcal{ME}(u_0)\leq\nu_*.
$$
Since $\nu_*<\nu_*\big(\frac{k-4\nu_*^{k/2}}{k-4}\big)^{s_c}$, Lemma~\ref{lem:energy-trapping} implies that the corresponding
solution is global and satisfies
$$
    0<\mathcal{MK}(u(t))\leq\nu_*,
    \quad \forall \,    t\in\R.
$$
Thus, the solution remains in the region where
Theorem~\ref{thm:focus} applies. Consequently, for
sufficiently regular solutions for which the centers of mass
and energy are well defined, we have
$$
    \frac{d}{dt}
    \bigl(\langle x\rangle_M-\langle x\rangle_E\bigr)(t)
    \geq
    \frac{k^2}{2(k+2)^2M(u)E(u)}
    \left(\int_{\R}u(t,x)^{k+2}\,dx\right)^2.
$$
Therefore, under the preceding conditions, the center of
energy moves strictly to the left relative to the center
of mass throughout the evolution. The persistence of this
monotonicity property is precisely what allows us to adapt
the concentration-compactness and rigidity argument of
\cite{CamposLinaresSantos2026} (see also
\cite{FarahLinaresPastorVisciglia2018}) to the
mass-supercritical focusing equation.
\end{remark}

Although $N[Q]=0$ forces $\nu_*<1$,
this does not exclude the possibility that $N[u]>0$
throughout the region strictly below the ground state.

The following proposition shows that, for certain values
of $k$, the usual mass-energy and mass-kinetic energy
conditions below the ground state are not sufficient to
ensure monotonicity. More precisely, we construct a family
of perturbations of $Q$ satisfying both conditions but
for which $N[u]<0$.

The construction relies on a suitable choice of the
perturbation direction, determined by the following
two constants, defined for $k>4$:
\begin{align*}
    c_{\mathrm{ME}}(k)
    &:=
    \frac{(k+4)(5k+4)
    +\sqrt{2(k-4)(k+2)(k+4)(5k+4)}}
    {k(k+2)(k+8)},
\end{align*}
and
\begin{align*}
 c_{\mathrm N}(k)
    &:=
    \frac{(k+1)(5k+4)}
    {k(k+2)(k-1)}.    
\end{align*}
As we shall see in the proof, the first constant provides
a lower bound ensuring that the perturbation lies below
both ground-state thresholds, while the second provides
an upper bound ensuring that $N[u]<0$. The compatibility
of these two bounds determines the range of exponents
for which the construction applies.

\begin{proposition}\label{prop:counterexample-below}
Let $k\in\{6,8,10,12\}$ and $\mu=-1$.
Then 
$c_{\mathrm{ME}}(k)<c_{\mathrm N}(k)$, and 
there exists
a family $\{u_\eps\}_{\eps>0}\subset H^2(\R)$ satisfying:
\begin{itemize}
    \item [-] $0<\mathcal{MK}(u_\eps)<1$,
    \item [-] $0<\mathcal{ME}(u_\eps)<1$,
    \item [-] $N[u_\eps]<0$,
\end{itemize}
for all  $\eps\ll1$. Moreover,
$u_\eps\to Q$ in $H^2(\R)$ as $\eps\to0^+$. In particular, the monotonicity
property fails even under both of the usual conditions
below the ground-state threshold.
\end{proposition}

\begin{proof}
Since $ N[Q]=0$, and
$$
    \mathcal{MK}(Q)=\mathcal{ME}(Q)=1
$$
our aim is to find a perturbation of $Q$ that simultaneously
decreases the three quantities $\mathcal{MK}$, $\mathcal{ME}$,
and $N$. To this end, we consider the family
$$
    u_\eps:=Q+\eps(Q-cQ^{k+1}),
$$
where $c>0$ is to be chosen. The idea is to choose $c$ so that the first nonvanishing
term in each of the corresponding expansions has the
desired sign.

We first observe that the first integral of the ground-state
equation,
$$
    Q_x^2=Q^2-\frac{2}{k+2}Q^{k+2},
$$
together with integration by parts, yields the identity, for $p>0$
\begin{equation}\label{eq:moment}
    \int_{\R}Q^{p+k}\,dx
    =\frac{p(k+2)}{2p+k}
    \int_{\R}Q^p\,dx.
\end{equation}
In particular, successive applications of \eqref{eq:moment}
give
\begin{align*}
    \int_{\R}Q^{k+2}\,dx
    &=\frac{2(k+2)}{k+4}M(Q),\\
    \int_{\R}Q^{2k+2}\,dx
    &=\frac{2(k+2)^3}{(k+4)(3k+4)}M(Q),\\
    \int_{\R}Q^{3k+2}\,dx
    &=\frac{4(k+1)(k+2)^4}
    {(k+4)(3k+4)(5k+4)}M(Q).
\end{align*}

Expanding $\mathcal{MK}(u_\eps)$, $\mathcal{ME}(u_\eps)$,
and $N[u_\eps]$ around $\eps=0$, and using the preceding
moment identities together with the ground-state equation to evaluate the corresponding Taylor
coefficients, we obtain
\begin{align}
    \mathcal{MK}(u_\eps)
    &=1+
    \frac{2(3k+4-k(k+2)c)}{3k+4}\eps
    +O(\eps^2),
    \label{eq:MKexp}\\
    \mathcal{ME}(u_\eps)
    &=1-
    \frac{k^2 P_k(c)}
    {(k-4)(k+4)(3k+4)(5k+4)}\eps^2
    +O(\eps^3),
    \label{eq:MEexp}\\
    N[u_\eps]
    &=
    \frac{2k^4M(Q)^2}
    {(k+4)^2(3k+4)(5k+4)}
    \bigl(k(k+2)(k-1)c-(k+1)(5k+4)\bigr)\eps
    +O(\eps^2),
    \label{eq:Nexp}
\end{align}
where
\begin{align*}
     P_k(c)
    &:=
    k^2(k+2)^2(k+8)c^2
    -2k(k+2)(k+4)(5k+4)c
    +(k+4)(3k+4)(5k+4).
\end{align*}

It is worth noting that, unlike in \eqref{eq:MKexp}
and \eqref{eq:Nexp}, the linear term in \eqref{eq:MEexp}
vanishes. This is a consequence of the fact that $Q$ is
a critical point of the mass-energy
functional. Indeed, the ground-state equation gives
$$
    E'(Q)=-Q,
$$
and
$$
M'(Q)=2Q,
$$
and hence, using the expression for $E(Q)$,
$$
    \mathcal{ME}'(Q)=0.
$$
Thus, to determine whether the perturbation lies below the
mass-energy threshold, it is necessary to consider the
second-order term.

We now determine the values of $c$ for which the three
expansions have the desired signs. From \eqref{eq:MKexp},
the condition $\mathcal{MK}(u_\eps)<1$ holds for all
sufficiently small $\eps>0$ provided that
\begin{equation}\label{eq:c-MK}
    c>\frac{3k+4}{k(k+2)}.
\end{equation}
On the other hand, \eqref{eq:Nexp} shows that
$N[u_\eps]<0$ provided that
\begin{equation}\label{eq:c-N}
    c<c_{\mathrm N}(k).
\end{equation}
Finally, by \eqref{eq:MEexp}, it suffices to require
$ P_k(c)>0$ in order to have
$\mathcal{ME}(u_\eps)<1$. Since $ P_k$ is a
quadratic polynomial with positive leading coefficient
and its larger root is precisely $c_{\mathrm{ME}}(k)$,
this condition is satisfied whenever
\begin{equation}\label{eq:c-ME}
    c>c_{\mathrm{ME}}(k).
\end{equation}

It remains to show that these three restrictions on $c$
are compatible. To this end, direct substitution yields
$$
     P_k\left(\frac{3k+4}{k(k+2)}\right)
    =-2(k-4)(k+2)(3k+4)<0.
$$
Consequently, $\frac{3k+4}{k(k+2)}$ lies strictly between
the two roots of $ P_k$, and therefore
$$
    \frac{3k+4}{k(k+2)}<c_{\mathrm{ME}}(k).
$$
In particular, condition \eqref{eq:c-ME} already implies
\eqref{eq:c-MK}.

On the other hand, we have
$$
    c_{\mathrm N}(k)-\frac{3k+4}{k(k+2)}
    =\frac{2(k+2)}{k(k-1)}>0,
$$
and
$$
     P_k(c_{\mathrm N}(k))
    =
    -\frac{2(k+2)(5k+4)}{(k-1)^2}
    \bigl(k^3-10k^2-25k-20\bigr).
$$
For $k\leq12$, we observe that
$$
    k^3-10k^2-25k-20=(k-12)(k+1)^2-2(k+4)<0.
$$
It follows that $ P_k(c_{\mathrm N}(k))>0$.
Since $c_{\mathrm N}(k)$ lies to the right of a point
where $ P_k$ is negative, it must lie to the
right of its larger root. We have therefore established
$$
    \frac{3k+4}{k(k+2)}
    <c_{\mathrm{ME}}(k)
    <c_{\mathrm N}(k).
$$

This shows that any choice
$$
    c_{\mathrm{ME}}(k)<c<c_{\mathrm N}(k)
$$
simultaneously satisfies \eqref{eq:c-MK},
\eqref{eq:c-N}, and \eqref{eq:c-ME}. Hence, by
\eqref{eq:MKexp}--\eqref{eq:Nexp}, we conclude that
$$
    \mathcal{MK}(u_\eps)<1,\quad
    \mathcal{ME}(u_\eps)<1,\quad
    N[u_\eps]<0
$$
for all sufficiently small $\eps>0$. Positivity of the
mass and energy follows by continuity, since $M(Q)>0$
and $E(Q)>0$ for $k>4$.

Finally, since $Q-cQ^{k+1}\in\mathcal S(\R)$, we have
$u_\eps\to Q$ in $H^2(\R)$ as $\eps\to0^+$.
This completes the proof.
\end{proof}

\begin{remark}
For $k\geq14$, we have $c_{\mathrm{ME}}(k)>c_{\mathrm N}(k)$,
so the above construction no longer yields counterexamples
below the ground-state threshold. This leaves open the
possibility that, for sufficiently large $k$, the monotonicity property holds throughout the region determined by
$\mathcal{MK}(u)<1$ and $\mathcal{ME}(u)<1$.
In view of the fact that $\nu_*(k)\to1$ as $k\to\infty$,
it is a natural question to ask whether the sharp ground-state threshold
can be attained for sufficiently large values of $k$.
\end{remark}

\section{Existence of a critical solution}\label{sec:critical}

Throughout this section, we follow the concentration-compactness argument developed in \cite{CamposLinaresSantos2026} for the defocusing $k$-dispersion generalized Benjamin-Ono equation, with $\alpha=2$ (see also \cite{FarahLinaresPastorVisciglia2018} for the defocusing \eqref{eq:gkdv}). More precisely, we use the scattering criterion in Proposition \ref{prop:scattering-criterion}, the long-time perturbation theory \cite[Proposition 4.4]{CamposLinaresSantos2026} (see also \cite[Proposition 3.6]{FarahLinaresPastorVisciglia2018}), the wave operators \cite[Proposition 3.5]{CamposLinaresSantos2026} (see also \cite[Definition 3.7 and Remark 3.8]{FarahLinaresPastorVisciglia2018}), as well as the linear profile decomposition and the decoupling of the mass, kinetic energy and energy given in \cite[Theorem 4.2]{CamposLinaresSantos2026} (see also \cite[Theorem 4.2 and Lemma 4.3]{FarahLinaresPastorVisciglia2018}). These results are independent of the sign of the nonlinearity, except for the global existence of the solutions involved, which in the defocusing case follows from the coercivity of the energy. In the focusing case, this coercivity is only available below the ground-state threshold, and the argument in \cite[Section 4]{CamposLinaresSantos2026} (see also \cite[Section 5]{FarahLinaresPastorVisciglia2018}), based on the continuity in $A$ of the supremum of $\|u\|_{S(\R)}$ over solutions with $M(u)+E(u)<A$, does not apply directly, since rescaled data may leave the region below the ground state. We therefore define the critical level as an infimum over a class invariant under the flow, and verify that the restrictions on the mass and energy are inherited by the nonlinear profiles.

Given $\nu\in(0,\nu_*)$, we define
$$
    \mathcal A_\nu:=
    \left\{
        v\in H^1(\R):
        \mathcal{MK}(v)<1,\quad
        \mathcal{ME}(v)\leq
        \nu\left(\frac{k-4\nu^{k/2}}{k-4}\right)^{s_c}
    \right\}.
$$
Recall that, by the energy-trapping argument, every solution with initial data in $\mathcal A_\nu$ is global and satisfies
$$
    \sup_{t\in\R}\mathcal{MK}(u(t))\leq\nu<\nu_*.
$$

\begin{proposition}[Existence and compactness of a critical solution]
\label{prop:critical-solution}
Let $k>4$ be even and $\nu\in(0,\nu_*)$. Suppose that there exists a solution with initial data in $\mathcal A_\nu$ which does not scatter in $H^1(\R)$. Then there exists a nonzero global solution $u_c\in C(\R:H^1)$ of \eqref{eq:gkdv} satisfying

\begin{enumerate}[label=$(\roman*)$]
    \item $ u_c(0)\in\mathcal A_\nu$;
    \item $\sup_{t\in\R}\mathcal{MK}(u_c(t))\leq\nu<1$;
    \item $\|u_c\|_{S([0,\infty))}=\infty.$
\end{enumerate}

Moreover, there exists a continuous function $x:[0,\infty)\to\R$ such that the set
$$
    \left\{u_c(t,\cdot+x(t)):t\geq0\right\} \subset H^1(\R)
$$
is precompact in $H^1(\R)$.
\end{proposition}

\begin{proof}
The proof follows the arguments of \cite[Section 4]{CamposLinaresSantos2026} (see also \cite[Lemma 5.3, Theorem 5.4 and Proposition 5.5]{FarahLinaresPastorVisciglia2018}). We give the details concerning the restrictions on the mass and energy of the nonlinear profiles.

First, by the sharp Gagliardo-Nirenberg inequality, we have, for $v\in\mathcal A_\nu$
$$
    E(v)\geq\frac12\left(1-\frac4k\nu^{k/2}\right)
    \|\partial_xv\|_{L^2}^2.
$$
In particular
$$
    M(v)+E(v)\approx\|v\|_{H^1}^2.
$$
We define the critical level
$$
    A_c:=\inf\left\{
        M(u_0)+E(u_0):
        u_0\in\mathcal A_\nu,\quad
        \|u\|_{S(\R)}=\infty
    \right\},
$$
where $u$ denotes the solution of \eqref{eq:gkdv} with initial data $u_0$. By the small-data theory and the coercivity of the energy, we have $0<A_c<\infty$.

Let $(u_{0,n})\subset\mathcal A_\nu$ be a minimizing sequence, with corresponding solutions $(u_n)$, such that
$$
    M(u_{0,n})+E(u_{0,n})\to A_c,
$$
and
$$
\|u_n\|_{S(\R)}=\infty.
$$
Since the symmetry $(t,x)\mapsto(-t,-x)$ preserves $\mathcal A_\nu$, $M$ and $E$, we may also assume that $\|u_n\|_{S([0,\infty))}=\infty$ for every $n$. By the coercivity of the energy, $(u_{0,n})$ is bounded in $H^1(\R)$. Thus, by the linear profile decomposition (see \cite[Theorem 4.2]{CamposLinaresSantos2026}; see also \cite[Theorem 4.2]{FarahLinaresPastorVisciglia2018}), after passing to a subsequence, there exist linear profiles $\psi^j\in H^1(\R)$, sequences of time and space translations $(t_n^j)$ and $(x_n^j)$ in $\R$, and remainders $W_n^J\in H^1(\R)$ such that, for every $J\geq1$,
$$
    u_{0,n}
    =\sum_{j=1}^J U(t_n^j)\psi^j(\cdot-x_n^j)
    +W_n^J.
$$
The parameters satisfy
$$
    |t_n^i-t_n^j|+|x_n^i-x_n^j|\to\infty,
$$
for $ i\neq j$, and the remainder satisfies
$$
    \lim_{J\to\infty}\limsup_{n\to\infty}
    \|U(t)W_n^J\|_{S(\R)}=0.
$$
Moreover, for every fixed $J\geq1$, we have
\begin{align*}
    M(u_{0,n})
    &=\sum_{j=1}^J M(\psi^j)+M(W_n^J)+o_n(1),\\
    \|\partial_xu_{0,n}\|_{L^2}^2
    &=\sum_{j=1}^J\|\partial_x\psi^j\|_{L^2}^2
    +\|\partial_xW_n^J\|_{L^2}^2+o_n(1).
\end{align*}
Since $\mathcal{MK}(u_{0,n})\leq\nu$, these identities imply that
$$
    \mathcal{MK}(\psi^j)
    \leq\limsup_{n\to\infty}\mathcal{MK}(u_{0,n})
    \leq\nu,
$$
and, similarly,
$$
    \limsup_{n\to\infty}\mathcal{MK}(W_n^J)\leq\nu.
$$
Since the linear group preserves both the mass and the kinetic energy, we also have
$$
    \mathcal{MK}(U(t_n^j)\psi^j)
    =\mathcal{MK}(\psi^j)\leq\nu<1.
$$
Therefore, by the sharp Gagliardo-Nirenberg inequality, the energy of each linear profile is nonnegative, as is the energy of the remainder for sufficiently large $n$. On the other hand, by the energy decoupling (see \cite[Theorem 4.2]{CamposLinaresSantos2026}; see also \cite[Lemma 4.3]{FarahLinaresPastorVisciglia2018}),
$$
    E(u_{0,n})
    =\sum_{j=1}^J E(U(t_n^j)\psi^j)
    +E(W_n^J)+o_n(1).
$$
The nonnegativity of the individual energies below the ground state implies that
$$
    E(U(t_n^j)\psi^j)\leq E(u_{0,n})+o_n(1).
$$
We now let $v^j$ denote the nonlinear profile associated with $(\psi^j,(t_n^j))$ (see the proof of \cite[Lemma 4.5]{CamposLinaresSantos2026}; see also \cite[Definition 3.7 and Remark 3.8]{FarahLinaresPastorVisciglia2018}). More precisely, passing to a subsequence, we may assume that $t_n^j\to\overline t^{\,j}\in[-\infty,+\infty]$. If $\overline t^{\,j}\in\R$, we define $v^j$ as the solution of \eqref{eq:gkdv} with
$$
    v^j(\overline t^{\,j})=U(\overline t^{\,j})\psi^j.
$$
If $\overline t^{\,j}=\pm\infty$, we construct $v^j$ by means of the corresponding wave operator, so that
$$
    \lim_{t\to\pm\infty}
    \|v^j(t)-U(t)\psi^j\|_{H^1}=0.
$$
In either case, $v^j$ is initially defined on an interval containing $t_n^j$ for sufficiently large $n$ and satisfies
$$
    \|v^j(t_n^j)-U(t_n^j)\psi^j\|_{H^1}\to0.
$$
By conservation of mass and energy and continuity of these functionals in $H^1(\R)$, we obtain
$$
    M(v^j)=M(\psi^j),
$$
and
$$
  E(v^j)=\lim_{n\to\infty}E(U(t_n^j)\psi^j).
$$
Combining these identities with the decoupling of mass and energy, we obtain
$$
    \mathcal{ME}(v^j)
    \leq\limsup_{n\to\infty}\mathcal{ME}(u_{0,n})
    \leq\nu\left(\frac{k-4\nu^{k/2}}{k-4}\right)^{s_c}.
$$
Furthermore, by the approximation in $H^1$ and the invariance of the mass and kinetic energy under the linear flow,
$$
    \lim_{n\to\infty}\mathcal{MK}(v^j(t_n^j))
    =\mathcal{MK}(\psi^j)\leq\nu<1.
$$
In particular, $\mathcal{MK}(v^j(t_n^j))<1$ for sufficiently large $n$. Applying the energy-trapping argument at such a time, we conclude that each nonlinear profile extends globally and satisfies
$$
    \sup_{t\in\R}\mathcal{MK}(v^j(t))
    \leq\nu<\nu_*.
$$
Hence, $v^j(t)\in\mathcal A_\nu$ for every $t\in\R$.
Moreover, the decoupling of mass and energy gives
$$
    \sum_{j=1}^{\infty}\big(M(v^j)+E(v^j)\big)\leq A_c.
$$
By the definition of $A_c$, every nonlinear profile satisfying
$$
    M(v^j)+E(v^j)<A_c
$$
scatters in $H^1(\R)$. Since the perturbation theory and the estimates of the interactions between distinct profiles are independent of the sign of the nonlinearity, the argument in \cite[Lemma 4.5 and Section 4.3]{CamposLinaresSantos2026} (see also \cite[Lemma 5.3 and Theorem 5.4]{FarahLinaresPastorVisciglia2018}) applies to the class $\mathcal A_\nu$. We therefore obtain a nonzero global solution $u_c$ satisfying
$$
    M(u_c)+E(u_c)=A_c,
$$
$$
\|u_c\|_{S(\R)}=\infty,
$$
and
$$
    \sup_{t\in\R}\mathcal{MK}(u_c(t))\leq\nu<\nu_*.
$$
By the symmetry $(t,x)\mapsto(-t,-x)$, we may assume that $\|u_c\|_{S([0,\infty))}=\infty$. Finally, since $\mathcal A_\nu$ is invariant under the nonlinear flow, the compactness argument in \cite[Lemma 4.5]{CamposLinaresSantos2026} (see also \cite[Proposition 5.5]{FarahLinaresPastorVisciglia2018}) applies to $u_c$, yielding the desired precompactness.
\end{proof}

\begin{proposition}\label{prop:nontrivial_localization}
Suppose that the conclusion of Theorem \ref{thm:main} does not hold. Then, there exist $\nu\in(0,\nu_*)$, $A>0$, a global solution $u_c$ to \eqref{eq:gkdv} with
\begin{equation}
    \sup_{t\in\R}\mathcal{MK}(u_c(t))\leq\nu,
\end{equation}
\begin{equation}
\|u_c\|_{L^\infty_tH^1_x(\R\times\R)}\leq A,    
\end{equation}
and a function $x:[0,\infty)\to\R$ and $\tilde R(u_c)>0$ independent of time such that
\begin{equation}\label{eq:nontrivial_localization}
    \inf_{t \geq 0}\; \int_{|x-x(t)|\leq \tilde R(u_c)} |u_c(t,x)|^{k+2} \, dx >0.
\end{equation}
\end{proposition}

\begin{proof}
Let $u_0$ satisfy the hypotheses of Theorem \ref{thm:main} and be such that the corresponding solution does not scatter. Since the function $z\mapsto z\big(\tfrac{k-4z^{k/2}}{k-4}\big)^{s_c}$ is continuous and increasing on $[0,1]$, vanishes at $z=0$ and is larger than $\nu_*$ at $z=\nu_*$, there exists $\nu\in(0,\nu_*)$ such that
$$
    \nu\left(\frac{k-4\nu^{k/2}}{k-4}\right)^{s_c}=\nu_*.
$$
Hence $u_0\in\mathcal A_\nu$, and Proposition \ref{prop:critical-solution} provides $u_c$ and $x$. The bound in $H^1$ follows from the conservation of mass and energy and the coercivity of the energy.

Suppose now that \eqref{eq:nontrivial_localization} fails for every $\tilde R>0$. Then, for every $n\in\N$, there exists $t_n\geq0$ such that
$$
    \int_{|x|\leq n}|u_c(t_n,x+x(t_n))|^{k+2}\,dx\leq\frac1n.
$$
By precompactness, passing to a subsequence, $u_c(t_n,\cdot+x(t_n))\to w$ in $H^1(\R)$, and therefore in $L^{k+2}(\R)$. It follows that $w=0$. However, by the conservation of mass,
$$
    M(w)=M(u_c)>0,
$$
a contradiction.
\end{proof}

\section{Rigidity argument}\label{sec:rigidity}
Throughout this section, assume that $u$ is a global solution of \eqref{eq:gkdv} and that there exists $A>0$ such that
\begin{equation}
    \|u\|_{L^{\infty}_tH^1_x(\R\times\R)} \leq A.
\end{equation}
Since all the estimates in this section are bounded by constants depending only on $A$, an approximation argument with smooth initial data allows us to assume, without loss of generality, that $u$ is smooth in time and space. Our approach is close to the one in \cite{KimKwon2019} and \cite{CamposLinaresSantos2026}.
\subsection{Localized Interaction Functional}
Let $R>1$ and $\varphi_R \in C^\infty_c(\R)$ be an even bump function such that:
\begin{itemize}
    \item $0\leq \varphi_R (x)\leq 1$, for all $x \in \R$,
    \item $\varphi_R(x) = 1$ if $|x| \leq R$,
    \item $\varphi_R(x) = 0$ if $|x| \geq R+ R^{1/2}$.
\end{itemize}
We can impose that its derivatives satisfy 
$$
\|\varphi_R^{(j)}\|_{L^\infty} \lesssim R^{-j/2},
$$
for every positive integer $j$. We also define 
\begin{equation}\label{eq:def_psi_R}
\psi_R(x) = \displaystyle\int_0^x \varphi_R^2 * \varphi_R^2 (\ell) \, \frac{d\ell}{R},    
\end{equation}
and $\varphi_{R,\ell}(x) = \varphi_{R}(x-\ell)$
so that one can write
\begin{equation}\label{psi_prime}
    \psi'_R(x-y) = \int_{-\infty}^{+\infty} \varphi_{R,\ell}^2(x)\varphi^2_{R,\ell}(y) \frac{d\ell}{R}.
\end{equation}
We also note that 
\begin{equation}
    \|\psi_R\|_{L^{\infty}}\lesssim R.
\end{equation}
For a solution $u$ to \eqref{eq:gkdv}, define the interaction functional
\begin{equation}\label{Z_def}
    Z_R(t) := \iint \psi_R(x-y) \rho(t,x)\,e(t,y)\, dx dy,
\end{equation}
where $\rho(t,x) = \rho[u(t,x)]$ and $e(t,x)=e[u(t,x)]$ denote the mass and energy densities, respectively. 

Since $\|\psi_R\|_{L^\infty}\lesssim R$, if $\|u\|_{ L^{\infty}_t H^{1}_x}\leq A$, then
\begin{equation}
\sup_{t \in \mathbb{R}} |Z_R(t)| \lesssim_A R .
\end{equation}

The following lemma provides control of $Z_R'(t)$.

\begin{lemma}\label{lem_Z_bound}

   The following holds, for all $t\geq 0$:
   \begin{align}
       Z'_R(t) = \int N[\varphi_{R,\ell}\,u(t)]\,\frac{d\ell}{R} + O_A\left(R^{-\frac12}\right).
   \end{align}
   
\end{lemma}

The proof relies on the localization estimates below.
\begin{lemma}
    \label{lem:localizing_indiv}
    The following bounds hold.
    \begin{align}
    \int \varphi_{R,\ell}^2(x)u_{xx}^2(x)\,dx &= \int [\partial_{xx}(\varphi_{R,\ell}u)]^2(x)\,dx + O_A\left(R^{-\frac12}\right),\label{eq:loc_1}\\
         \int \varphi_{R,\ell}^2(x)u_x^2(x)\,dx &= \int [\partial_{x}(\varphi_{R,\ell}u)]^2(x)\,dx + O_A\left(R^{-\frac12}\right),\label{eq:loc_2}\\
         \iint \varphi_{R,\ell}^2(x)u^{p+2}(x)\,dx\,\frac{d\ell}{R} &= \iint (\varphi_{R,\ell}u)^{p+2}(x)\,dx\,\frac{d\ell}{R} + O_A\left(R^{-\frac12}\right),\quad \text{with} \quad p\in\{k,2k\}\label{eq:loc_3}\\
        \iint \varphi_{R,\ell}^2(x)u^{k}(x)u_x^2(x)\,dx\,\frac{d\ell}{R} &= \iint (\varphi_{R,\ell}u)^{k}(x)[\partial_{x}(\varphi_{R,\ell}u)]^2(x)\,dx\,\frac{d\ell}{R}+ O_A\left(R^{-\frac12}\right),\label{eq:loc_4}
         \\
         \hspace{-1cm}\iiint \varphi_{R,\ell}^2(x)\,\varphi_{R,\ell}^2(y)\,u^{k+2}(x)\,u^{k+2}(y)\,dx\,dy\,\frac{d\ell}{R} &= \iiint (\varphi_{R,\ell}u)^{k+2}(x)(\varphi_{R,\ell}u)^{k+2}(y)\,dx\,dy\,\frac{d\ell}{R} + O_A\left(R^{-\frac12}\right).\label{eq:loc_5}
    \end{align}
\end{lemma}
\begin{proof}
    We start with \eqref{eq:loc_1}. Since $\|\varphi_R'\|_{L^\infty}+\|\varphi_R''\|_{L^\infty} \lesssim R^{-1/2}$,
    \begin{align}
\int[\partial_{xx}(\varphi_{R,\ell} u)]^2\,dx 
- \int\varphi_{R,\ell}^2 u_{xx}^2 \,dx 
&= \int[\varphi_{R,\ell}\, u_{xx} 
+ 2  \varphi_{R,\ell}'\, u_x +\,  \varphi_{R,\ell}''\, u]^2\,dx 
- \int\varphi_{R,\ell}^2 u_{xx}^2\,dx\\
&=  2\int  \varphi_{R,\ell} \,\varphi_{R,\ell}'\, \partial_{x}(u_x^2) \,dx
+ 2\int \varphi_{R,\ell}\, \varphi_{R,\ell} ''\, u\,u_{xx}\,dx   
+ O_A\left(R^{-\frac12}\right)    \\
&=-2\int  (\varphi_{R,\ell} \, \varphi_{R,\ell}')'\, u_x^2\,dx  
-2\int \varphi_{R,\ell}\, \varphi_{R,\ell} ''\, u_{x}^2  \,dx\\
&\quad-2\int (\varphi_{R,\ell}\, \varphi_{R,\ell} '')'\, u\,u_{x}  \,dx
+ O_A\left(R^{-\frac12}\right)
\\&= O_A\left(R^{-\frac12}\right).
\end{align}
For \eqref{eq:loc_2}, we have
$$
    \int[\partial_{x}(\varphi_{R,\ell} u)]^2\,dx
    - \int\varphi_{R,\ell}^2 u_{x}^2 \,dx
    =\int\Big(2\varphi_{R,\ell}\,\varphi_{R,\ell}'\,u\,u_x+(\varphi_{R,\ell}')^2u^2\Big)\,dx
    =O_A\left(R^{-\frac12}\right).
$$ For \eqref{eq:loc_3}, by the support properties of $\varphi_{R,\ell}$,
\begin{align}
    0\leq\iint [\varphi_{R,\ell}^2(x)-\varphi_{R,\ell}^{p+2}(x)]u^{p+2}(x)\,dx\,\frac{d\ell}{R} &\leq \int\left(\int_{R\leq|x-\ell|\leq R+R^{1/2}} \frac{d\ell}{R}\right)\, u^{p+2}(x)\,dx=O_A\left(R^{-\frac12}\right).
\end{align}
Similarly, for \eqref{eq:loc_4}, we estimate
\begin{align}
    \iint u^{k}(x)\varphi_{R,\ell}^2(x)&u_x^2(x)\,dx\,\frac{d\ell}{R}
    -\iint u^{k}(x)[\partial_x(\varphi_{R,\ell}(x)u(x))]^2\,dx\,\frac{d\ell}{R} 
    \\&=-2\iint u^{k}(x)\varphi_{R,\ell}(x)\varphi_{R,\ell}'(x)u(x)u_x(x)\,dx\,\frac{d\ell}{R} - \iint u^{k}(x)[\varphi_{R,\ell}'(x)u(x)]^2\,dx\,\frac{d\ell}{R}
    \\&=O_A\left(R^{-\frac12}\right)
\end{align}
and
\begin{align}
    0\leq\iint (1-\varphi_{R,\ell}^k(x))u^{k}(x)[\partial_x(\varphi_{R,\ell}(x)u(x))]^2\,dx\,\frac{d\ell}{R}&\leq2\int\left(\int_{R\leq|x-\ell|\leq R+R^{1/2}}\,\frac{d\ell}{R}\right) u^{k}(x)u_x^2(x)\,dx +O_A\left(R^{-\frac12}\right)
    \\&\lesssim \frac{1}{R^{1/2}}\|u\|_{L^\infty_x}^k\int u_x^2(x)\, dx + O_A\left(R^{-\frac12}\right)
    \\&=O_A\left(R^{-\frac12}\right).
\end{align}
Summing the two above inequalities, we finish the proof of \eqref{eq:loc_4}. Finally, for \eqref{eq:loc_5}, we write
\begin{align}
    \varphi_{R,\ell}^2(x)\,\varphi_{R,\ell}^2(y)-\varphi_{R,\ell}^{k+2}(x)\,\varphi_{R,\ell}^{k+2}(y)
    =[\varphi_{R,\ell}^2-\varphi_{R,\ell}^{k+2}](x)\,\varphi_{R,\ell}^2(y)
    +\varphi_{R,\ell}^{k+2}(x)\,[\varphi_{R,\ell}^2-\varphi_{R,\ell}^{k+2}](y),
\end{align}
bound the remaining integral of $u^{k+2}$ uniformly in $\ell$, and apply \eqref{eq:loc_3}.
\end{proof}
\begin{proof}[Proof of Lemma \ref{lem_Z_bound}]
    We rely on integration by parts to obtain a truncated version of the monotonicity formula.  
    For the sake of readability, we often omit the $t$ variable throughout the proof.
    
    By \eqref{eq:energy-local} and integration by parts,
\begin{align}
    Z_R' &= -\iint \psi_R(x-y) \rho(x)\,
 \partial_{yyy}e(y) \, \, dy\, dx+\iint \psi_R(x-y) \rho(x)\,
 \partial_y\kappa(y)\, dy \,dx\\
&\quad-\iint \psi_R(x-y) \partial_{xxx}\rho(x)\,
 e(y) \, \, dy\, dx+\iint \psi_R(x-y) \partial_x j(x)\,
e(y)\, dy \,dx\\
&=-\iint \psi_R'''(x-y) \rho(x)\,
 e(y) \,dy\, dx
 +\iint \psi_R'(x-y) \rho(x)
\, \kappa(y)\, dy \,dx\\
&\quad+\iint \psi_R'''(x-y) \rho(x)\,
 e(y) \,dy\, dx
 -\iint \psi_R'(x-y) j(x)
\, e(y)\, dy \,dx \label{eq:Z_derivative}
\end{align}
The first and third terms cancel. For the second term, we write
\begin{equation}
    \iint \psi_R'(x-y) \rho(x)
\, \kappa(y)\, dy \,dx = \iiint \varphi_{R,\ell}^2(x) u^2(x)\,\varphi_{R,\ell}^2(y)\,\left[\frac32u_{yy}^2
       -2(k+1)u^k u_y^2
       +\frac12u^{2k+2}\right](y)\,\frac{d\ell}{R} \,dx\,dy.
\end{equation}
We now use Lemma \ref{lem:localizing_indiv} to estimate each term of the expansion. We start with the high-order term in $y$.
\begin{align}
    \iiint \varphi_{R,\ell}^2(x) u^2(x)\,\varphi_{R,\ell}^2(y)\,u_{yy}^2(y)\,\frac{d\ell}{R} \,dx\,dy &= \iiint \varphi_{R,\ell}^2(x) u^2(x)\,[\partial_{yy}(\varphi_{R,\ell}\,u)]^2(y)\,\frac{d\ell}{R} \,dx\,dy \\&\quad+ O_A\left(R^{-\frac12}\right)\int u^2(x) \int \varphi_{R}^2(x-\ell) \,\frac{d\ell}{R} \,dx\\
    &= \iiint \varphi_{R,\ell}^2(x) u^2(x)\,[\partial_{yy}(\varphi_{R,\ell}\,u)]^2(y)\,\frac{d\ell}{R} \,dx\,dy + O_A\left(R^{-\frac12}\right).\\
\end{align}
The other two terms are treated with \eqref{eq:loc_4} and \eqref{eq:loc_3}, respectively:
\begin{align}
    \iiint \varphi_{R,\ell}^2(x) u^2(x)\,\varphi_{R,\ell}^2(y)\,u^k(y)u_{y}^2(y)\,\frac{d\ell}{R} \,dx\,dy &= \iiint (\varphi_{R,\ell} u)^2(x)\,(\varphi_{R,\ell}u)^k(y)[\partial_{y}(\varphi_{R,\ell}\,u)]^2(y)\,\frac{d\ell}{R} \,dx\,dy \\&\quad+ O_A\left(R^{-\frac12}\right)\int u^2(x) \,dx\\
    &= \iiint (\varphi_{R,\ell} u)^2(x)\,(\varphi_{R,\ell}u)^k(y)[\partial_{y}(\varphi_{R,\ell}\,u)]^2(y)\,\frac{d\ell}{R} \,dx\,dy \\&\quad+ O_A\left(R^{-\frac12}\right),
\end{align}
and
\begin{align}
    \iiint \varphi_{R,\ell}^2(x) u^2(x)\,\varphi_{R,\ell}^2(y)\,u^{2k+2}(y)\,\frac{d\ell}{R} \,dx\,dy &= \iiint (\varphi_{R,\ell} u)^2(x)\,(\varphi_{R,\ell}u)^{2k+2}(y)\,\frac{d\ell}{R} \,dx\,dy + O_A\left(R^{-\frac12}\right)\int u^2(x) \,dx\\
    &= \iiint (\varphi_{R,\ell} u)^2(x)\,(\varphi_{R,\ell}u)^{2k+2}(y)\,\frac{d\ell}{R} \,dx\,dy + O_A\left(R^{-\frac12}\right).\\
\end{align}
This allows us to conclude
\begin{equation}
    \iiint \varphi_{R,\ell}^2(x)\rho[u](x) \varphi_{R,\ell}^2(y)\kappa[u](y)\,\frac{d\ell}{R}\,dx\,dy = \iiint \rho[\varphi_{R,\ell}u](x) \kappa[\varphi_{R,\ell}u](y)\,\frac{d\ell}{R}\,dx\,dy + O_A\left(R^{-\frac12}\right).
\end{equation}
We now treat the last integral in \eqref{eq:Z_derivative}. By Lemma \ref{lem:localizing_indiv}, equation \eqref{eq:loc_2},
\begin{align}
\iiint \varphi_{R,\ell}^2(x) u_x^2(x) \, \varphi_{R,\ell}^2(y) u_y^2(y)    \, \frac{d\ell}{R}\,dx\,dy&=\iiint [\partial_x(\varphi_{R,\ell} u)]^2(x) \, [\partial_y(\varphi_{R,\ell} u)]^2(y)    \, \frac{d\ell}{R}\,dx\,dy\\
&\quad + O_A\left(R^{-\frac12}\right)\int u_y^2(y) \int  \varphi_{R}^2(y-\ell)\, \frac{d\ell}{R}\,dy\\
&\quad+ O_A\left(R^{-\frac12}\right)\iint [\partial_x(\varphi_{R,\ell} u)]^2(x) \,     \, \frac{d\ell}{R}\,dx\\
&=\iiint [\partial_x(\varphi_{R,\ell} u)]^2(x) \, [\partial_y(\varphi_{R,\ell} u)]^2(y)    \, \frac{d\ell}{R}\,dx\,dy+O_A\left(R^{-\frac12}\right),
\end{align}
where we expanded the square in the error term $[\partial_x(\varphi_{R,\ell}u)]^2 = [ \varphi_{R,\ell}'u+ \varphi_{R,\ell}u_x]^2 $ and estimated each term analogously.

Similarly, by \eqref{eq:loc_3} and \eqref{eq:loc_2}, respectively,
\begin{align}
    \iiint \varphi_{R,\ell}^2(x) u_x^2(x) \, \varphi_{R,\ell}^2(y) u^{k+2}(y)    \, \frac{d\ell}{R}\,dx\,dy &= \iiint \varphi_{R,\ell}^2(x) u_x^2(x) \, (\varphi_{R,\ell} u)^{k+2}(y)    \, \frac{d\ell}{R}\,dx\,dy +O_A\left(R^{-\frac12}\right)\\
    &=\iiint [\partial_x(\varphi_{R,\ell}u)]^2(x) \, (\varphi_{R,\ell}u)^{k+2}(y)    \, \frac{d\ell}{R}\,dx\,dy \\&\quad+O_A\left(R^{-\frac12}\right)\left(\int u^{k+2}(y) \int \varphi_{R}^{k+2}(y-\ell)\,\frac{d\ell}{R}\,dy+1\right)\\
    &=\iiint [\partial_x(\varphi_{R,\ell}u)]^2(x) \, (\varphi_{R,\ell}u)^{k+2}(y)    \, \frac{d\ell}{R}\,dx\,dy +O_A\left(R^{-\frac12}\right).
    \end{align}
Finally, by \eqref{eq:loc_5},
\begin{align}
    \iiint \varphi_{R,\ell}^2(x) u^{k+2}(x) \, \varphi_{R,\ell}^2(y) u^{k+2}(y)    \, \frac{d\ell}{R}\,dx\,dy = \iiint (\varphi_{R,\ell}u)^{k+2}(x) \, (\varphi_{R,\ell}u)^{k+2}(y)    \, \frac{d\ell}{R}\,dx\,dy + O_A\left(R^{-\frac12}\right),
\end{align}
which finishes the proof of 
\begin{equation}
    \iiint \varphi_{R,\ell}^2(x)j[u](x) \varphi_{R,\ell}^2(y)e[u](y)\,\frac{d\ell}{R}\,dx\,dy = \iiint j[\varphi_{R,\ell}u](x) e[\varphi_{R,\ell}u](y)\,\frac{d\ell}{R}\,dx\,dy + O_A\left(R^{-\frac12}\right),
\end{equation}
and of the lemma.
\end{proof}
\subsection{Closure}
Finally, in this section we complete the proof of our main result by showing that the critical solution constructed in Section~\ref{sec:critical} does not exist.
\begin{theorem}\label{thm:rigidity}
Let $\nu\in(0,\nu_*)$. There does not exist a solution $u$ to \eqref{eq:gkdv} with $\sup_{t\in\R}\mathcal{MK}(u(t))\leq\nu$ and $\|u\|_{L^\infty_tH^1_x}\leq A$ satisfying \eqref{eq:nontrivial_localization}.
\end{theorem}
\begin{proof}
Suppose that $u$ is such a solution, so that there exist  $\tilde R(u)>0$ and $\varepsilon_0(u)>0$ independent of time, and a function $x:[0,\infty) \to \R$, such that  \begin{equation}\label{eq:nontrivial_localization_closure}
		\inf_{t \geq 0}\;\int_{|x-x(t)|\leq \tilde R(u)} |u(t,x)|^{k+2} \, dx \geq \varepsilon_0(u)>0.
	\end{equation}

Let $R \geq 2\tilde R(u)$ and let $Z_R(t)$ be the localized interaction functional defined in
\eqref{Z_def}. Recall that we have
$$
\sup_{t\geq0} |Z_R(t)| \lesssim_A R.
$$
We first observe that $M(\varphi_{R,\ell}u)\leq M(u)$ and
$$
    \|\partial_x(\varphi_{R,\ell}u)\|_{L^2}\leq\|u_x\|_{L^2}+\frac{C}{R^{1/2}}\|u\|_{L^2}.
$$
Hence, since $\nu<\nu_*$, we have $\mathcal{MK}(\varphi_{R,\ell}u(t))\leq\nu_*$ for every $\ell\in\R$ and $t\geq0$, if $R$ is large enough. Moreover, for $|\ell-x(t)|\leq R/2$, the set $\{|x-x(t)|\leq\tilde R(u)\}$ is contained in $\{|x-\ell|\leq R\}$, where $\varphi_{R,\ell}=1$. Therefore, by Lemma~\ref{lem_Z_bound} and Theorem~\ref{thm:focus},
\begin{align}
    Z_R'(t)&\geq\frac{3k^2}{8(k+2)^2}\int_{|\ell-x(t)|\leq R/2}\left(\int(\varphi_{R,\ell}u)^{k+2}(t,x)\,dx\right)^2\frac{d\ell}{R}
    +O_A\left(R^{-\frac12}\right)\\
    &\geq\frac{3k^2}{8(k+2)^2}\,\varepsilon_0(u)^2+O_A\left(R^{-\frac12}\right),
\end{align}
for all $t \geq 0$. Increasing $R$ if necessary, we conclude that $ t \lesssim_{u} |Z_R(t)|+|Z_R(0)| \lesssim_A R$ for all $t \geq 0$, which is a contradiction.
\end{proof}

\begin{proof}[Proof of Theorem \ref{thm:main}]
Let $u_0$ be as in the statement. The solution is global by Lemma \ref{lem:energy-trapping}. Suppose that it does not scatter. Then Proposition \ref{prop:nontrivial_localization} provides a solution which is ruled out by Theorem \ref{thm:rigidity}.
\end{proof}

\bibliographystyle{amsplain}

\end{document}